\documentclass[12pt]{article}

\date{{December 6, 2026}}

\PassOptionsToPackage{dvipsnames,svgnames,x11names}{xcolor}
\usepackage{xcolor}
\definecolor{labelkey}{rgb}{0,0.08,0.45}
\definecolor{refkey}{rgb}{0,0.6,0.0}
\definecolor{Brown}{rgb}{0.45,0.0,0.05}
\definecolor{lime}{rgb}{0.00,0.8,0.0}
\definecolor{lblue}{rgb}{0.5,0.5,0.99}
\definecolor{OliveGreen}{rgb}{0,0.6,0}
\definecolor{tyrianpurple}{rgb}{0.4, 0.01, 0.24}
\definecolor{myseagreen}{HTML}{3FBC9D}
\definecolor{myblue}{rgb}{0.9,0.9,0.98}
\colorlet{hlcyan}{cyan!30}

\newif\ifshowdraftlabels
\showdraftlabelsfalse
\ifshowdraftlabels\usepackage{showkeys}\fi

\usepackage{lmodern} 
\usepackage{mathpazo} 
\usepackage{microtype}
\usepackage{subcaption} 
\usepackage[T1]{fontenc}
\usepackage{mathtools}
\usepackage{amssymb}
\IfFileExists{stmaryrd.sty}{\usepackage{stmaryrd}}{}
\usepackage{empheq}

\usepackage{hyperref}
\hypersetup{
  colorlinks=true,
  linkcolor=refkey,
  urlcolor=lblue,
  citecolor=magenta
}

\usepackage{amsthm}
\makeatletter
\def\th@plain{%
  \thm@notefont{}%
  \itshape 
}
\def\th@definition{%
  \thm@notefont{}%
  \normalfont 
}

\usepackage[capitalize,nameinlink]{cleveref}
\makeatother
\newtheorem{theorem}{Theorem}[section]
\newtheorem{lemma}[theorem]{Lemma}
\newtheorem{corollary}[theorem]{Corollary}
\newtheorem{proposition}[theorem]{Proposition}

\newtheorem{fact}[theorem]{Fact}
\newtheorem{remark}[theorem]{Remark}
\crefname{theorem}{Theorem}{Theorems}
\Crefname{theorem}{Theorem}{Theorems}
\crefname{fact}{Fact}{facts}
\Crefname{fact}{Fact}{facts}
\crefname{equation}{}{equations}
\crefname{chapter}{Appendix}{chapters}
\crefname{item}{}{items}
\crefname{enumi}{}{}

\IfFileExists{nicematrix.sty}{\usepackage{nicematrix}}{}
\usepackage{booktabs}
\IfFileExists{siunitx.sty}{\usepackage{siunitx}}{}
\usepackage{tikz}
\usepackage[color=myseagreen]{todonotes}
\IfFileExists{soul.sty}{\usepackage{soul}}{}
\usepackage{nameref}
\usepackage{graphicx}
\usepackage{float}
\usepackage[shortlabels,inline]{enumitem}
\setlist[enumerate]{nosep}
\usepackage{relsize}

\usepackage[margin=1in,footskip=0.4in]{geometry}
\makeatletter

\let\orig@label\label

\renewcommand{\label}[1]{%
  \begingroup
  \def\@currentlabelname{}%
  \ifx\current@theorem\relax\else
    \def\@currentlabelname{\current@theorem}%
  \fi
  \ifx\cref@currentlabel\undefined\else
    \let\@currentlabelname\cref@currentlabel
  \fi
  \orig@label{#1}%
  \endgroup
}

\AtBeginEnvironment{theorem}{\def\current@theorem{theorem}}
\AtBeginEnvironment{proposition}{\def\current@theorem{proposition}}
\AtBeginEnvironment{fact}{\def\current@theorem{fact}}
\makeatother

\newcommand{\seppthree}{\setlength{\itemsep}{-3pt}}

\newcommand{\Pj}[1]{\ensuremath{\mathrm{P}_{#1}}}

\newcommand{\bId}{\ensuremath{\operatorname{\mathbf{Id}}}}

\newcommand{\bx}{\ensuremath{\mathbf{x}}}

\newcommand{\bzero}{\ensuremath{\boldsymbol{0}}}

\newcommand{\weakly}{\ensuremath{\:{\rightharpoonup}\:}}

\newcommand{\nnn}{\ensuremath{{n\in\mathbb{N}}}}

\newcommand{\thalb}{\ensuremath{\tfrac{1}{2}}}
\newcommand{\menge}[2]{\big\{{#1}~\big|~{#2}\big\}}

\newcommand{\scal}[2]{\left\langle{#1},{#2}\right\rangle}

\newcommand{\RR}{\ensuremath{\mathbb{R}}}

\newcommand{\RP}{\ensuremath{\mathbb{R}_+}}
\newcommand{\RPP}{\ensuremath{\mathbb{R}_{++}}}
\newcommand{\RM}{\ensuremath{\mathbb{R}_-}}

\newcommand{\NN}{\ensuremath{\mathbb{N}}}

\DeclareMathOperator*{\argmin}{argmin}

\newcommand{\Id}{\ensuremath{\operatorname{Id}}}

\newcommand{\bX}{\ensuremath{\mathbf{X}}}
\newcommand{\bH}{\ensuremath{\mathbf{H}}}

\newcommand{\bK}{\ensuremath{\mathbf{K}}}

\newcommand{\by}{\ensuremath{\mathbf{y}}}
\newcommand{\bz}{\ensuremath{\mathbf{z}}}

\providecommand{\norm}[1]{\lVert#1\rVert}

\providecommand{\bw}{\mathbf{w}}

\newcommand{\mybluebox}[1]{\colorbox{myblue}{\hspace{1em}#1\hspace{1em}}}

\author{
Heinz H.\ Bauschke\thanks{\raggedright
Mathematics, University
of British Columbia,
Kelowna, B.C.\ V1V~1V7, Canada. E-mail:
\texttt{heinz.bauschke@ubc.ca}.}~~~and~
Tran Thanh Tung\thanks{\raggedright
Mathematics, University
of British Columbia,
Vancouver, B.C.\ V6T~1Z4, Canada. 
 E-mail: \texttt{tung.tran@ubc.ca}.}
}

\usepackage{accents}
\newcommand{\usm}{{s}_-}
\newcommand{\urm}{{\rho}_-}

\title{\textsf{{
FISTA converges only weakly}}}

\begin{document}
\allowdisplaybreaks
\maketitle
\enlargethispage{\baselineskip}

\begin{abstract}
  Beck and Teboulle's FISTA is a celebrated algorithm for minimizing the
  sum of two convex functions, one of which is smooth.
  The convergence of its iterates remained elusive until October 2025,
  when Jang and Ryu as well as Bo\c{t}, Fadili, and Nguyen proved weak
  convergence.
  In this paper, we show that this convergence may fail to be strong. {\color{black} This failure also occurs for 
  the Chambolle--Dossal parameters as well as for 
  Nesterov's accelerated gradient method.}
\end{abstract}



\small
\section{Introduction}
\label{s:intro}

Throughout this paper,
we assume that
\begin{empheq}[box=\mybluebox]{equation}
  \label{e:X}
  \text{$X$ is an \emph{infinite-dimensional} real Hilbert space,}
\end{empheq}
with inner product $\scal{\cdot}{\cdot}$ and induced norm
$\norm{\cdot}$.

The fast iterative shrinkage-thresholding algorithm (FISTA) of Beck and
Teboulle \cite{BeckTeboulle} is one of the most popular methods for
minimizing the sum of two convex functions, one of which is smooth.
While the function values converge with the rate $O(1/n^2)$,
the convergence of the iterates themselves remained elusive until
October 2025, when Jang and Ryu \cite{JangRyu} as well as
Bo\c{t}, Fadili, and Nguyen \cite{BFN} proved weak convergence;
see \cite{BM26} for a step-by-step introduction to this milestone.
In infinite-dimensional Hilbert spaces, one cannot expect more than weak
convergence in general: already for the proximal gradient method, which
contains the method of alternating projections as a special case, strong
convergence may fail because of Hundal's seminal example \cite{Hundal}.
In the opposite direction, FISTA does converge strongly for affinely
constrained convex quadratic minimization \cite{BBGM}.
\emph{
  The goal of this paper is to provide an explicit example in which the
  FISTA iterates converge weakly but not strongly.}
Our example is a convex quadratic minimized over a closed convex cone;
it is based on the construction recently
used in \cite{BT26b} for an alternating projection example.

Let us recall this construction.
We assume that we are given a curve of unit
vectors that satisfies
\begin{empheq}[box=\mybluebox]{equation}
  \label{e:Kurve}
  u\colon\RP\to X
  \quad\text{and}\quad
  (\forall s,t\in\RP)\quad \scal{u(s)}{u(t)}=e^{-(s-t)^2}.
\end{empheq}
Such curves exist\footnote{For instance, if $(e_k)_{k\geq0}$ is an orthonormal
  sequence in $X$, then one may take
  \begin{equation*}
    u(t):=e^{-t^2}\sum_{k=0}^{\infty}
    \sqrt{\frac{2^k}{k!}}\,t^k e_k.
  \end{equation*}} in every infinite-dimensional real Hilbert space
\cite{BT26}.
We also assume that
\begin{subequations}
  \label{e:f}
  \begin{empheq}[box=\mybluebox]{align}
    \label{e:f0}
    f
    \;\text{is twice continuously differentiable on
      an open interval containing $\RP$,}
  \end{empheq}
  and that $f$ satisfies the following conditions:
  \begin{empheq}[box=\mybluebox]{align}
    f'(0)e^{-2f(0)}&\leq\thalb,\label{e:f1}\\[0.2em]
    \int_0^\infty\frac{dt}{f'(t)}&<\infty,\label{e:f2}\\[0.2em]
    (\forall t\in\RP)\quad 2&\leq f'(t)-2t,\label{e:f3}\\[0.2em]
    (\forall t\in\RP)\quad 0&\leq f''(t),\label{e:f4}\\[0.2em]
    (\forall t\in\RP)\quad f''(t)&\leq
    2+\thalb\big(f'(t)-2t\big)^2.\label{e:f5}
  \end{empheq}
\end{subequations}
Examples include $f(t)=(1+t)^3$ and $f(t)=2e^t$;
see \cite[Examples~2.1 and 2.3]{BT26b}.
The sets we work with reside in the real Hilbert space
\begin{empheq}[box=\mybluebox]{align}
  \label{e:bX}
  \bX:=\RR\times X,
\end{empheq}
with the usual inner product and norm.
As in \cite{BT26b}, we define the hyperplane
\begin{empheq}[box=\mybluebox]{align}
  \label{e:bH}
  \bH:=\{0\}\times X,
\end{empheq}
the curve
\begin{empheq}[box=\mybluebox]{align}
  \label{e:bw}
  \bw\colon\RP\to\bX\colon t\mapsto\big(e^{-f(t)},u(t)\big),
\end{empheq}
and the cone
\begin{empheq}[box=\mybluebox]{align}
  \label{e:bK}
  \bK:=\text{the closed convex cone generated by }
  \{\bw(t)\}_{t\in\RP}.
\end{empheq}

We now turn to the optimization problem. We set
\begin{empheq}[box=\mybluebox]{equation}
  \label{e:F}
  F:=\thalb d_{\bH}^2 +\iota_{\bK}.
\end{empheq}
The function $\thalb d_{\bH}^2$ is convex and differentiable, and its gradient
$\Id-\Pj{\bH}$ is nonexpansive, i.e., Lipschitz continuous
with constant $1$.
Because $F\geq0$ and $F^{-1}(0)=\bH\cap\bK=\{\bzero\}$
(see \cref{f:cone} below), we have
\begin{equation}
  \label{e:argminF}
  \argmin F=\{\bzero\}.
\end{equation}
The proximal gradient operator of $F$ with step size $1$ is the
composition of the gradient step $\Id-\nabla\thalb d_{\bH}^2 =\Pj{\bH}$ followed by the
proximal mapping of $\iota_{\bK}$, which is $\Pj{\bK}$; i.e., it is
\begin{empheq}[box=\mybluebox]{equation}
  \label{e:T}
  T:=\Pj{\bK}\Pj{\bH}.
\end{empheq}
Given momentum coefficients $(\beta_n)_{n\geq0}$ in $\RP$ and a starting
point $\bx_0\in\bX$, we consider the iteration
\begin{empheq}[box=\mybluebox]{equation}
  \label{e:inertial}
  \by_0:=\bx_0
  \quad\text{and}\quad
  (\forall n\geq0)\quad
  \bx_{n+1}:=T\by_n,
  \quad
  \by_{n+1}:=\bx_{n+1}+\beta_n(\bx_{n+1}-\bx_n).
\end{empheq}
{\color{black}
For \emph{FISTA}, one has $\beta_n:=(t_n-1)/t_{n+1}$ with 
$t_0=1$.
}

We now describe our main result (\cref{t:fista}).
Let $s_0\in\RP$ and $\rho_0\in\RPP$, and 
{\color{black} consider the iteration \cref{e:inertial} } with 
$\bx_0:=\rho_0\bw(s_0)$.
Then every iterate $\bx_n$ lies on a generating ray of $\bK$, 
{\color{black}
and the sequences 
$(\bx_n)_{n\geq 0}$ and
$(\by_n)_{n\geq 0}$ are \emph{not}
strongly convergent. 
If $(\bx_n)_{n\geq 0}$ is bounded, then 
it converges weakly to the
unique minimizer $\bzero$ of $F$, but the associated 
sequence of norms converges 
to some $\rho_\infty>0$. 
(The same conclusion holds for $(\by_n)_{n\geq 0}$ 
if, in addition, 
$\bx_n-\by_n\to\bzero$.)
}

The remainder of this paper is organized as follows.
{\color{black}
In \cref{s:aux}, we collect the results that we need from \cite{BT26b}
and \cite{BC2017}.
\cref{s:orbits} shows that each $\bx_n$ lies on a generating ray of $\bK$, and \cref{s:radii} gives a uniform positive lower bound on $\rho_n$.
The main result is presented in \cref{s:main}, 
where we also discuss the Beck--Teboulle parameters, 
the Chambolle--Dossal parameters, and Nesterov's accelerated 
gradient method.
}

\section{Auxiliary results}
\label{s:aux}

We recall properties of $f$, $\bH$, and $\bK$ established in
\cite{BT26b}. As in \cite{BT26b}, we set
\begin{empheq}[box=\mybluebox]{equation}
  \label{e:Q}
  Q\colon\RP\to\RR\colon t\mapsto
  \frac{f'(t)e^{-2f(t)}}{2\big(1+e^{-2f(t)}\big)}.
\end{empheq}

\begin{fact}[{\cite[Lemma~2.4]{BT26b}}]
  \label{f:f}
  For every $t\in\RP$, the following hold:
  \begin{enumerate}[label=(\roman*), ref=(\roman*), font=\normalfont]
    \item \label{f:f1}
          $f(t)>t^2$ and $f'(t)\geq2(1+t)>0$.
    \item \label{f:f2}
          $0\leq f''(t)\leq\big(f'(t)\big)^2$.
          Moreover, $1/f'$ is decreasing on $\RP$.
    \item \label{f:f3}
          $0<e^{-2f(t)}\leq e^{-2f(0)}\leq\tfrac14$.
  \end{enumerate}
\end{fact}

\begin{fact}[{\cite[Proposition~2.5]{BT26b}}]
  \label{f:Q}
  The function $Q$ is continuous, positive, and strictly
  decreasing on $\RP$. Moreover, $Q(t)\to0$ as $t\to\infty$, and
  $Q(0)<\tfrac14$. Finally, for every $s\in\RP$, there exists a unique
  $s_+\in\RPP$ such that $s_+-s=Q(s_+)$.
\end{fact}

As in \cite[Equation~(22)]{BT26b}, this allows us to define the operator
\begin{empheq}[box=\mybluebox]{equation}
  \label{e:S}
  S\colon\RP\to\RPP\colon s\mapsto s_+,
  \qquad s_+-s=Q(s_+).
\end{empheq}
\begin{corollary}
  \label{c:S}
  The function $S$ is continuous and strictly increasing on $\RP$. Moreover, $S(s)>s$ for every $s\in\RP$.
\end{corollary}
\begin{proof}
  By \cref{f:Q}, $\Id-Q$ is continuous and strictly increasing on $\RP$,
  {\color{black} with range $\left[-Q(0),\infty\right[$.
  By \cref{e:S}, $S$ is the
  restriction of $(\Id-Q)^{-1}$ to $\RP$.}
  Hence, $S$ is also continuous and strictly increasing; moreover,
  $S(s)>s$ for every $s\in\RP$ because $Q>0$.
\end{proof}

\begin{fact}[{\cite[Corollary~2.9]{BT26b}}]
  \label{f:onestep}
  Let $s\in\RP$, set $s_+:=S(s)$, and let $t\in\RP$. Then
  \begin{equation}
    \label{e:onestep}
    e^{-(s-t)^2}
    \leq\frac{e^{-(s_+-s)^2}}{1+e^{-2f(s_+)}}
    \Big(e^{-(s_+-t)^2}+e^{-f(s_+)-f(t)}\Big).
  \end{equation}
\end{fact}

By \cref{e:Kurve} and \cref{e:bw},
the sum in the large parentheses in
\cref{e:onestep} is $\scal{\bw(s_+)}{\bw(t)}$; moreover, equality holds
in \cref{e:onestep} when $t=s_+$. In \cite{BT26b}, \cref{f:onestep} is
the key to projecting a single generating direction onto $\bK$:

\begin{fact}[{\cite[Proposition~4.2 and Equation~(56)]{BT26b}}]
  \label{f:PKone}
  Let $\rho\in\RP$ and $s\in\RP$. Then
  \begin{equation}
    \label{e:PKone}
    \Pj{\bK}\big(0,\rho u(s)\big)=\rho_+\bw\big(S(s)\big),
    \quad\text{where}\quad
    \rho_+:=\rho\frac{e^{-(S(s)-s)^2}}{1+e^{-2f(S(s))}}.
  \end{equation}
\end{fact}

We shall use \cref{f:onestep} in the same way to project points that
involve two generating directions.

\begin{fact}[{\cite[Equation~(45) and Proposition~4.1]{BT26b}}]
  \label{f:cone}
  The following hold:
  \begin{enumerate}[label=(\roman*), ref=(\roman*), font=\normalfont]
    \item \label{f:cone1}
          $\bK^\ominus
            =\menge{(\gamma,y)\in\RR\times X}%
            {(\forall t\in\RP)\;\gamma e^{-f(t)}+\scal{y}{u(t)}\leq0}$.
    \item \label{f:cone2}
          $\bH\cap\bK=\{\bzero\}$.
  \end{enumerate}
\end{fact}

\begin{fact}[{\cite[Proposition~6.28]{BC2017}}]
  \label{f:projcone}
  Let $\bx$ and $\by$ be in $\bX$. Then $\by=\Pj{\bK}\bx$ if and only if
  $\by\in\bK$, $\bx-\by\in\bK^\ominus$, and $\scal{\bx-\by}{\by}=0$.
\end{fact}

Since we will be working with extrapolated points, we shall repeatedly use
convexity in the following form.

\begin{lemma}
  \label{l:extrap}
  Let $I$ be an interval in $\RR$, let $\varphi\colon I\to\RR$ be convex,
  let $x,x_-\in I$, and let $\alpha\in\RP$ be such that
  $x+\alpha(x-x_-)\in I$. Then
  \begin{equation*}
    \varphi\big(x+\alpha(x-x_-)\big)
    \geq\varphi(x)+\alpha\big(\varphi(x)-\varphi(x_-)\big).
  \end{equation*}
\end{lemma}
\begin{proof}
  Set $y:=x+\alpha(x-x_-)$. Then $(1+\alpha)x=y+\alpha x_-$,
  and so
  \begin{equation*}
    x=\frac{1}{1+\alpha}\,y+\frac{\alpha}{1+\alpha}\,x_-
  \end{equation*}
  is a convex combination of $y$ and $x_-$. Hence the convexity of
  $\varphi$ gives
  \begin{equation*}
    \varphi(x)\leq\frac{1}{1+\alpha}\,\varphi(y)
    +\frac{\alpha}{1+\alpha}\,\varphi(x_-).
  \end{equation*}
  Multiplying by $1+\alpha$, we obtain
  $\varphi(y)\geq(1+\alpha)\varphi(x)-\alpha\varphi(x_-)
    =\varphi(x)+\alpha\big(\varphi(x)-\varphi(x_-)\big)$.
\end{proof}

\section{Projecting extrapolated points}
\label{s:orbits}

The points $\Pj{\bH}\by_n$ that arise in \cref{e:inertial} involve two
generating directions. The following result shows that their projections
onto $\bK$ can be computed as in \cite{BT26b}, after an extrapolation
step in the parameter.

\begin{lemma}[projecting an extrapolated point]
  \label{l:tworay}
  Let $\beta\in\RP$, let $\rho,\urm\in\RPP$, and let $s,\usm\in\RP$ with
  $\usm<s$. Then there exists a unique $\tilde{s}\in\left[s,\infty\right[$
  such that, with ${s}_+:=S(\tilde{s})$, we have
  \begin{equation}
    \label{e:stilde}
    s=(1-\theta)\tilde{s}+\theta \usm,
    \quad\text{where}\quad
    \theta:=\frac{\beta\urm e^{-({s}_+-\usm)^2}}
    {(1+\beta)\rho e^{-({s}_+-s)^2}}<1,
  \end{equation}
  and $s<\tilde{s}$ $\Leftrightarrow$ $\beta>0$.
  Moreover,
  \begin{subequations}
    \label{e:PKz}
    \begin{align}
      \Pj{\bK}\Big(0,\rho u(s)+\beta\big(\rho u(s)-\urm u(\usm)\big)\Big)
               & ={\rho}_+\bw({s}_+),
      \quad\text{where}\quad                 \\
      {\rho}_+ & :=(1-\theta)(1+\beta)\rho\,
      \frac{e^{-({s}_+-s)^2}}{1+e^{-2f({s}_+)}}>0.
    \end{align}
  \end{subequations}
\end{lemma}
\begin{proof}
  Suppose first that $\beta=0$.
  Then $\theta=0$ and
  \cref{e:stilde} holds if and only if $\tilde{s}=s$; in this case,
  ${s}_+=S(s)$, the number ${\rho}_+$ is the number $\rho_+$
  of \cref{f:PKone}, and \cref{e:PKz} follows from \cref{f:PKone}.

  We  therefore assume that $\beta>0$.

  For $t\in\left[s,\infty\right[$, set
  \begin{equation*}
    \theta(t):=\frac{\beta\urm e^{-(S(t)-\usm)^2}}
    {(1+\beta)\rho e^{-(S(t)-s)^2}}
    =\frac{\beta\urm}{(1+\beta)\rho}\,e^{-(s-\usm)(2S(t)-s-\usm)}.
  \end{equation*}
  By \cref{c:S}, $S$ is continuous and strictly increasing with $S(t)>t$,
  and because $s-\usm>0$, the function $\theta$ is continuous,
  positive, and strictly decreasing, and $\theta(t)\to0$ as
  $t\to\infty$. Since $t-\usm>0$, we have, for every
  $\Theta\in\RR$,
  \begin{equation*}
    s=(1-\Theta)t+\Theta \usm
    \;\Leftrightarrow\;
    \Theta(t-\usm)=t-s
    \;\Leftrightarrow\;
    \Theta=\frac{t-s}{t-\usm}.
  \end{equation*}
  This, combined with $\frac{t-s}{t-\usm}\in\left[0,1\right[$, implies
  that $t$ satisfies \cref{e:stilde} (with $\tilde{s}$ replaced by $t$) if and
  only if $\psi(t)=0$, where
  \begin{equation*}
    \psi\colon\left[s,\infty\right[\to\RR\colon t\mapsto
    \frac{t-s}{t-\usm}-\theta(t).
  \end{equation*}
  The function $\psi$ is continuous and strictly increasing,
  $\psi(s)=-\theta(s)<0$, and $\psi(t)\to1$ as $t\to\infty$.
  By the Intermediate Value Theorem and the strict monotonicity of $\psi$,
  the function $\psi$ has exactly one zero $\tilde{s}$, and $\tilde{s}>s$. We've verified \cref{e:stilde}.

  Next, set $\bz:=\Big(0,\rho u(s)+\beta\big(\rho u(s)-\urm u(\usm)\big)\Big)$,
  and let $t\in\RP$. By \cref{e:Kurve} and \cref{e:bw},
  \begin{subequations}
    \label{e:261117a}
    \begin{align}
      \scal{\bz}{\bw(t)}
       & =\rho e^{-(s-t)^2}+\beta\big(\rho e^{-(s-t)^2}-\urm e^{-(\usm-t)^2}\big)
      =(1+\beta)\rho e^{-(s-t)^2}-\beta\urm e^{-(\usm-t)^2},
      \label{e:261117a1}                                                          \\
      \scal{\bw({s}_+)}{\bw(t)}
       & =e^{-({s}_+-t)^2}+e^{-f({s}_+)-f(t)}.
      \label{e:261117a2}
    \end{align}
  \end{subequations}
  By the definitions of $\theta$ and ${\rho}_+$, we also have
  \begin{subequations}
    \label{e:261117b}
    \begin{align}
      \theta(1+\beta)\rho e^{-({s}_+-s)^2}
       & =\beta\urm e^{-({s}_+-\usm)^2},
      \label{e:261117b1}                      \\
      (1-\theta)(1+\beta)\rho e^{-({s}_+-s)^2}
       & ={\rho}_+\big(1+e^{-2f({s}_+)}\big).
      \label{e:261117b2}
    \end{align}
  \end{subequations}
  The function
  $x\mapsto e^{({s}_+-x)^2-(t-x)^2}
    =e^{({s}_+-t)({s}_+ +t-2x)}$ is convex on $\RR$. Since
  $\theta<1$, \cref{e:stilde} can be rewritten as
  $\tilde{s}=s+\frac{\theta}{1-\theta}(s-\usm)$. Hence \cref{l:extrap},
  applied with $\alpha:=\theta/(1-\theta)$, yields
  \begin{equation*}
    e^{({s}_+-\tilde{s})^2-(t-\tilde{s})^2}
    \geq e^{({s}_+-s)^2-(t-s)^2}
    +\frac{\theta}{1-\theta}\Big(e^{({s}_+-s)^2-(t-s)^2}
    -e^{({s}_+-\usm)^2-(t-\usm)^2}\Big).
  \end{equation*}
  We multiply this inequality by
  $(1-\theta)(1+\beta)\rho e^{-({s}_+-s)^2}>0$ and treat the
  resulting terms separately. By \cref{e:261117b2}, the left-hand side
  becomes
  ${\rho}_+\big(1+e^{-2f({s}_+)}\big)
    e^{({s}_+-\tilde{s})^2}e^{-(\tilde{s}-t)^2}$. On the right-hand
  side, the first term becomes $(1-\theta)(1+\beta)\rho e^{-(s-t)^2}$,
  and, by \cref{e:261117b1}, the second term becomes
  $\theta(1+\beta)\rho e^{-(s-t)^2}-\beta\urm e^{-(\usm-t)^2}$.
  Altogether, we obtain
  \begin{subequations}
    \label{e:261117c}
    \begin{align}
      {\rho}_+\big(1+e^{-2f({s}_+)}\big)
      e^{({s}_+-\tilde{s})^2}e^{-(\tilde{s}-t)^2}
       & \geq(1+\beta)\rho e^{-(s-t)^2}-\beta\urm e^{-(\usm-t)^2}
      \\
       & =\rho e^{-(s-t)^2}
      +\beta\big(\rho e^{-(s-t)^2}-\urm e^{-(\usm-t)^2}\big).
    \end{align}
  \end{subequations}
  On the other hand, \cref{f:onestep}, applied with $s$ replaced by
  $\tilde{s}$, yields
  \begin{equation}
    \label{e:261117g}
    \big(1+e^{-2f({s}_+)}\big)e^{({s}_+-\tilde{s})^2}
    e^{-(\tilde{s}-t)^2}
    \leq e^{-({s}_+-t)^2}+e^{-f({s}_+)-f(t)}.
  \end{equation}
  Using first \cref{e:261117a1} and \cref{e:261117a2}, then
  \cref{e:261117c}, and finally \cref{e:261117g}, we obtain
  \begin{align*}
    \scal{\bz-{\rho}_+\bw({s}_+)}{\bw(t)}
     & =\rho e^{-(s-t)^2}
    +\beta\big(\rho e^{-(s-t)^2}-\urm e^{-(\usm-t)^2}\big)
                                                     -{\rho}_+\big(e^{-({s}_+-t)^2}
    +e^{-f({s}_+)-f(t)}\big)                  \\
     & \leq{\rho}_+\big(1+e^{-2f({s}_+)}\big)
    e^{({s}_+-\tilde{s})^2}e^{-(\tilde{s}-t)^2}
                             -{\rho}_+\big(e^{-({s}_+-t)^2}
    +e^{-f({s}_+)-f(t)}\big)                  \\
     & \leq0.
  \end{align*}
  Because $t\in\RP$ was arbitrary, \cref{e:bK} yields
  $\bz-{\rho}_+\bw({s}_+)\in\bK^\ominus$. Next, taking
  $t={s}_+$ in \cref{e:261117a1} and \cref{e:261117a2}, and using
  \cref{e:261117b1} and \cref{e:261117b2}, we obtain
  \begin{equation*}
    \scal{\bz}{\bw({s}_+)}
    =(1-\theta)(1+\beta)\rho e^{-({s}_+-s)^2}
    ={\rho}_+\big(1+e^{-2f({s}_+)}\big)
    ={\rho}_+\|\bw({s}_+)\|^2,
  \end{equation*}
  i.e.,
  $\scal{\bz-{\rho}_+\bw({s}_+)}{{\rho}_+\bw({s}_+)}=0$.
  Since ${\rho}_+\bw({s}_+)\in\bK$, \cref{f:projcone} implies
  \cref{e:PKz}.
\end{proof}

We now turn to the iteration \cref{e:inertial}. Let
$(\beta_n)_{n\geq0}$ be a sequence in $\RP$, let $s_0\in\RP$ and
$\rho_0\in\RPP$, and set $\beta_{-1}:=0$, $s_{-1}:=s_0$, and
$\rho_{-1}:=\rho_0$. As in \cite{BT26b}, we will fully describe the
iterates by the two scalar sequences $(s_n)_{n\geq0}$ and $(\rho_n)_{n\geq0}$.
Given $n\geq0$, $s_{n-1},s_n\in\RP$, and $\rho_{n-1},\rho_n\in\RPP$, we
set
\begin{empheq}[box=\mybluebox]{equation}
  \label{e:srho}
  s_{n+1}:=S(\tilde{s}_n)
  \quad\text{and}\quad
  \rho_{n+1}:=(1-\theta_n)(1+\beta_{n-1})\rho_n\,
  \frac{e^{-(s_{n+1}-s_n)^2}}{1+e^{-2f(s_{n+1})}},
\end{empheq}
where $\tilde{s}_n\in\left[s_n,\infty\right[$ is such that, with
$s_{n+1}=S(\tilde{s}_n)$,
\begin{equation}
  \label{e:thetan}
  s_n=(1-\theta_n)\tilde{s}_n+\theta_ns_{n-1},
  \quad\text{where}\quad
  \theta_n:=\frac{\beta_{n-1}\rho_{n-1}e^{-(s_{n+1}-s_{n-1})^2}}
  {(1+\beta_{n-1})\rho_ne^{-(s_{n+1}-s_n)^2}}<1.
\end{equation}
In \cref{p:orbit} below, we shall use \cref{l:tworay} to prove that
\cref{e:srho} and \cref{e:thetan} 
uniquely determine the sequences
$(s_n)_{n\geq0}$ and $(\rho_n)_{n\geq0}$, and that these sequences
describe the iterates of \cref{e:inertial}.

\begin{proposition}[the iterates stay on generating rays]
  \label{p:orbit}
  Let $(\beta_n)_{n\geq0}$ be a sequence in $\RP$, let $s_0\in\RP$ and
  $\rho_0\in\RPP$, and let $(\bx_n)_{n\geq0}$ and $(\by_n)_{n\geq0}$ be
  generated by \cref{e:inertial} with $\bx_0:=\rho_0\bw(s_0)$. Then
  \cref{e:srho} and \cref{e:thetan} uniquely
  determine the sequences
  $(s_n)_{n\geq0}$ and $(\tilde{s}_n)_{n\geq0}$ in $\RP$,
  $(\theta_n)_{n\geq0}$ in $\left[0,1\right[$, and $(\rho_n)_{n\geq0}$ in
  $\RPP$, and the following hold for every $n\geq0$:
  \begin{enumerate}[label=(\roman*), ref=(\roman*), font=\normalfont]
    \item \label{p:orbit1}
          $\bx_n=\rho_n\bw(s_n)$.
    \item \label{p:orbit2}
          $\tilde{s}_n\geq s_n$ and $s_{n+1}-s_n\geq Q(s_{n+1})>0$.
  \end{enumerate}
  Moreover, $(s_n)_{n\geq0}$ is strictly increasing and
  $s_n\to\infty$.
\end{proposition}
\begin{proof}
  We shall use two simple observations. First, \cref{e:bH}
  and \cref{e:bw} yield
  \begin{equation}
    \label{e:261117f}
    (\forall t\in\RP)\quad \Pj{\bH}\bw(t)=\big(0,u(t)\big).
  \end{equation}
  Second, if $s_{n+1}=S(\tilde{s}_n)$ and $\tilde{s}_n\geq s_n$, then
  \cref{e:S} and \cref{f:Q} yield
  \begin{equation}
    \label{e:261117e}
    s_{n+1}-s_n\geq s_{n+1}-\tilde{s}_n=Q(s_{n+1})>0.
  \end{equation}

  Next, we show by strong induction on $n\in\NN$ that $\tilde{s}_n$, $\theta_n$, $s_{n+1}$, and $\rho_{n+1}$
  are well defined by \cref{e:srho} and \cref{e:thetan}, with
  \begin{equation}
    \label{e:261117d}
    \rho_{n+1}>0,
    \quad
    \bx_{n+1}=\rho_{n+1}\bw(s_{n+1}),
    \quad
    \tilde{s}_n\geq s_n,
    \quad\text{and}\quad
    s_{n+1}-s_n\geq Q(s_{n+1})>0.
  \end{equation}
  \emph{Base case $n=0$.}
  Because $\beta_{-1}=0$, \cref{e:thetan} gives $\theta_0=0$ and hence
  $\tilde{s}_0=s_0$. Thus \cref{e:srho} becomes
  \begin{equation*}
    s_1=S(s_0)
    \quad\text{and}\quad
    \rho_1=\rho_0\frac{e^{-(S(s_0)-s_0)^2}}{1+e^{-2f(S(s_0))}}>0.
  \end{equation*}
  On the other hand, $\by_0=\bx_0=\rho_0\bw(s_0)$ by \cref{e:inertial},
  so $\Pj{\bH}\by_0=(0,\rho_0u(s_0))$ by \cref{e:261117f}. Using
  \cref{e:inertial}, \cref{e:T}, and \cref{f:PKone}, we obtain
  \begin{equation*}
    \bx_1=T\by_0=\Pj{\bK}\big(0,\rho_0u(s_0)\big)=\rho_1\bw(s_1).
  \end{equation*}
  Finally, \cref{e:261117e} holds for $n=0$. This proves
  \cref{e:261117d} for $n=0$.

  \emph{Induction hypothesis.}
  Let $n\geq1$, and suppose that \cref{e:261117d} holds with $n$
  replaced by $j$ for every $j\in\{0,\ldots,n-1\}$. Together with
  $\rho_0>0$ and $\bx_0=\rho_0\bw(s_0)$, this gives
  $\rho_{n-1},\rho_n\in\RPP$, $s_{n-1}<s_n$,
  \begin{equation*}
    \bx_{n-1}=\rho_{n-1}\bw(s_{n-1}),
    \quad\text{and}\quad
    \bx_n=\rho_n\bw(s_n).
  \end{equation*}

  \emph{Induction step.}
  We apply \cref{l:tworay} with $\beta:=\beta_{n-1}$, $\rho:=\rho_n$,
  $\urm:=\rho_{n-1}$, $s:=s_n$, and $\usm:=s_{n-1}$; this is possible
  because $s_{n-1}<s_n$. With these choices, \cref{e:thetan} becomes
  \cref{e:stilde}, and \cref{e:srho} becomes $s_{n+1}={s}_+$ and
  $\rho_{n+1}={\rho}_+$, with ${\rho}_+$ as in \cref{e:PKz}.
  Hence \cref{l:tworay} shows that $\tilde{s}_n$ is uniquely determined
  (namely, $\tilde{s}_n=\tilde{s}$), that $\theta_n$, $s_{n+1}$, and
  $\rho_{n+1}$ are well defined, and that $\rho_{n+1}>0$ and
  $\tilde{s}_n\geq s_n$. Next, \cref{e:inertial} gives
  \begin{equation*}
    \by_n=\bx_n+\beta_{n-1}(\bx_n-\bx_{n-1}).
  \end{equation*}
  Since $\Pj{\bH}$ is linear, the induction hypothesis and \cref{e:261117f}
  give
  \begin{equation*}
    \Pj{\bH}\by_n
    =\Big(0,\rho_nu(s_n)+\beta_{n-1}\big(\rho_nu(s_n)-\rho_{n-1}u(s_{n-1})\big)\Big).
  \end{equation*}
  Hence \cref{e:inertial}, \cref{e:T}, and \cref{e:PKz} yield
  \begin{equation*}
    \bx_{n+1}=T\by_n=\Pj{\bK}\Pj{\bH}\by_n=\rho_{n+1}\bw(s_{n+1}).
  \end{equation*}
  Finally, \cref{e:261117e} holds because $s_{n+1}=S(\tilde{s}_n)$ and
  $\tilde{s}_n\geq s_n$. This proves \cref{e:261117d} for $n$ and
  completes the induction.

  Items \ref{p:orbit1} and \ref{p:orbit2} follow from
  \cref{e:261117d}, and they show that $(s_n)_{n\geq0}$ is strictly
  increasing. If $(s_n)_{n\geq0}$ were bounded, then $s_n\to s_*$ for
  some $s_*\in\RP$, and \ref{p:orbit2} and the continuity of $Q$ would
  give $0=\lim_n(s_{n+1}-s_n)\geq Q(s_*)>0$, which is absurd. Hence
  $s_n\to\infty$.
\end{proof}

\section{A lower bound on the radii}
\label{s:radii}

We now show that the radii $\rho_n$ from \cref{p:orbit}
are bounded below by a positive constant that depends neither on
$n$ nor on the momentum coefficients.
To this end, we assume the following:
\begin{subequations}
  \label{e:p}
  \begin{empheq}[box=\mybluebox]{align}
    &s_0\in\RP \text{ and }
    p\colon\left[s_0,\infty\right[\to\RPP \text{ are such that }\\[0.2em]
    & \text{the function } x\mapsto x^2+\ln p(x)
    \text{ is convex on } \left[s_0,\infty\right[;
    \label{e:pa}                                  \\[0.2em]
    & (\forall s\geq s_0)\quad
    \big(1+e^{-2f(S(s))}\big)e^{(S(s)-s)^2}p(s)\leq p\big(S(s)\big).
    \label{e:pb}
  \end{empheq}
\end{subequations}
We first ensure the existence of the function $p$:

\begin{proposition}[a realization of $p$]
  \label{p:universal}
  Let $s_0\in\RP$, set
  \begin{equation}
    g\colon \RR\to\RR\colon
    t\mapsto \begin{cases}
      Q(s_0)+5/(2f'(s_0)), & \text{if $t\leq s_0$;} \\
      Q(t)+5/(2f'(t)),     & \text{if $t>s_0$,}
    \end{cases}
  \end{equation}
  and define
  \begin{equation}
    \label{e:p-univ}
    p\colon\left[s_0,\infty\right[\to\RPP\colon t\mapsto
    \exp\bigg(\int_{s_0}^{t}\int_{\tau-1}^{\tau}g(\sigma)\,d\sigma\,d\tau\bigg).
  \end{equation}
  Then $p$ satisfies \cref{e:p},
  $p$ is strictly increasing, $p(s_0)=1$, and
  \begin{equation}
    \label{e:pinf}
    p(t)\to p(\infty)
    :=\exp\bigg(\frac12Q(s_0)+\frac{5}{4f'(s_0)}
    +\frac14\ln\big(1+e^{-2f(s_0)}\big)
    +\frac52\int_{s_0}^{\infty}\frac{d\tau}{f'(\tau)}\bigg)
    <\infty.
  \end{equation}
\end{proposition}
\begin{proof}
  By \cref{f:Q} and \cref{f:f}\ref{f:f1}\&\ref{f:f2}, the functions $Q$
  and $1/f'$ are continuous, positive, and decreasing on $\RP$;
  moreover, $Q(0)<\frac14$ and $f'(0)\geq2$. Hence $g$ is continuous and
  decreasing, and $0<g\leq Q(0)+\frac{5}{2f'(0)}<\frac32$. Consequently,
  for every $t\geq s_0$,
  \begin{equation*}
    \frac{p'(t)}{p(t)} = (\ln p)'(t)=\int_{t-1}^{t}g(\sigma)\,d\sigma\geq g(t)>0
    \quad\text{and}\quad
    (\ln p)''(t)=g(t)-g(t-1)>-\tfrac32.
  \end{equation*}
  In particular, $p$ is strictly increasing, and clearly $p(s_0)=1$.

  \cref{e:pa}: On $\left[s_0,\infty\right[$, the second derivative of
  $x\mapsto x^2+\ln p(x)$ is $2+(\ln p)''(x)>\frac12>0$.

  \cref{e:pb}: Let $s\geq s_0$ and set $s_+:=S(s)$, so that
  $s_+-s=Q(s_+)$ by \cref{e:S}. Since $(\ln p)'\geq g$ on
  $\left[s_0,\infty\right[$ and $g$ is decreasing, we obtain, using the
  definition of $g$ (note that $s_+>s\geq s_0$) and \cref{e:Q},
  \begin{align*}
    \ln p(s_+)-\ln p(s)
     & = \int_s^{s_+} \int_{\tau-1}^{\tau} g(\sigma)\,d\sigma\,d\tau
    \geq\int_{s}^{s_+}g(\tau)\,d\tau                               \\
     & \geq(s_+-s)\,g(s_+)
    =\big(Q(s_+)\big)^2+\frac{5Q(s_+)}{2f'(s_+)}                   \\
     & =(s_+-s)^2+\frac{5e^{-2f(s_+)}}{4\big(1+e^{-2f(s_+)}\big)}.
  \end{align*}
  By \cref{f:f}\ref{f:f3}, we have $0<e^{-2f(s_+)}\leq\frac14$, so
  $4\big(1+e^{-2f(s_+)}\big)\leq5$; moreover, $\ln(1+x)\leq x$ for every
  $x\in\RP$. Hence
  \begin{equation*}
    \frac{5e^{-2f(s_+)}}{4\big(1+e^{-2f(s_+)}\big)}
    \geq e^{-2f(s_+)}
    \geq\ln\big(1+e^{-2f(s_+)}\big).
  \end{equation*}
  Combining the last two displays, we obtain
  $\ln p(s_+)\geq\ln p(s)+(s_+-s)^2+\ln\big(1+e^{-2f(s_+)}\big)$, and
  taking exponentials yields
  \begin{equation*}
    \big(1+e^{-2f(s_+)}\big)e^{(s_+-s)^2}p(s)\leq p(s_+),
  \end{equation*}
  which is \cref{e:pb} because $s_+=S(s)$.

  \cref{e:pinf}: Because the inner integral in \cref{e:p-univ} is positive, $\ln p(t)$ increases to
  $\int_{s_0}^{\infty}\int_{\tau-1}^{\tau}g(\sigma)\,d\sigma\,d\tau$ as
  $t\to\infty$. Substituting $\sigma=\tau+v-1$ in the inner integral,
  using Tonelli's theorem, and substituting back, we obtain
  \begin{align*}
    \lim_{t\to\infty}\ln p(t)
     & =\int_{s_0}^{\infty}\int_{\tau-1}^{\tau}g(\sigma)\,d\sigma\,d\tau
    =\int_{s_0}^{\infty}\int_0^1g(\tau+v-1)\,dv\,d\tau                   \\
     & =\int_0^1\int_{s_0}^{\infty}g(\tau+v-1)\,d\tau\,dv
    =\int_0^1\int_{s_0+v-1}^{\infty}g(\sigma)\,d\sigma\,dv.
  \end{align*}
  Because $g\equiv g(s_0)$ on $\left]-\infty,s_0\right]$, we have
  $\int_{s_0+v-1}^{s_0}g(\sigma)\,d\sigma=(1-v)g(s_0)$ for every
  $v\in[0,1]$, and therefore
  \begin{equation*}
    \int_0^1\int_{s_0+v-1}^{\infty}g(\sigma)\,d\sigma\,dv
    =\frac12g(s_0)+\int_{s_0}^{\infty}g(\sigma)\,d\sigma
    =\frac12g(s_0)+\int_{s_0}^{\infty}Q(\sigma)\,d\sigma
    +\frac52\int_{s_0}^{\infty}\frac{d\sigma}{f'(\sigma)}.
  \end{equation*}
  By \cref{e:Q}, $\frac{d}{d\sigma}\ln\big(1+e^{-2f(\sigma)}\big)=-4Q(\sigma)$;
  since $e^{-2f(\sigma)}\to0$ as $\sigma\to\infty$ by
  \cref{f:f}\ref{f:f1}, we obtain
  $\int_{s_0}^{\infty}Q(\sigma)\,d\sigma=\frac14\ln\big(1+e^{-2f(s_0)}\big)$.
  Together with \cref{e:f2} and the definition of $g$, which gives
  $\frac12g(s_0)=\frac12Q(s_0)+\frac{5}{4f'(s_0)}$, this yields
  \begin{equation*}
    \lim_{t\to\infty}p(t)
    =\exp\bigg(\frac12Q(s_0)+\frac{5}{4f'(s_0)}
    +\frac14\ln\big(1+e^{-2f(s_0)}\big)
    +\frac52\int_{s_0}^{\infty}\frac{d\tau}{f'(\tau)}\bigg)
    <\infty,
  \end{equation*}
  which is exactly \cref{e:pinf}.
\end{proof}

Returning to \cref{e:p} and
in view of \cref{f:PKone}, we see that
condition \cref{e:pb} says that one step of
alternating projections, from $\rho\bw(s)$
to $\rho_+\bw(S(s))$, does
not decrease the product of the radius and $p$, i.e.,
$\rho p(s)\leq\rho_+p(S(s))$. Condition \cref{e:pa} will allow us to handle
the momentum by means of \cref{l:extrap}, as in the proof of
\cref{l:tworay}.

\begin{proposition}
  \label{p:mono}
  Let $(\beta_n)_{n\geq0}$, $\rho_0$, $(s_n)_{n\geq0}$, and
  $(\rho_n)_{n\geq0}$ be as in \cref{p:orbit}, and let
  $p\colon\left[s_0,\infty\right[\to\RPP$ satisfy \cref{e:p}. Then
  $(\rho_np(s_n))_{n\geq0}$ is increasing; in particular,
  $\rho_n\geq\rho_0p(s_0)/p(s_n)$ for every $n\geq0$.
\end{proposition}
\begin{proof}
  Let $(\theta_n)$ and $(\tilde{s}_n)$ be as in
  \cref{e:srho} and \cref{e:thetan}.
  Fix $n\geq0$.
  By \cref{p:orbit}, we
  have
  \begin{equation*}
    \theta_n\in\left[0,1\right[,
    \quad
    s_0\leq s_{n-1}\leq s_n\leq\tilde{s}_n,
    \quad\text{and}\quad
    s_{n+1}=S(\tilde{s}_n).
  \end{equation*}
  Since $\theta_n<1$, the identity
  $s_n=(1-\theta_n)\tilde{s}_n+\theta_ns_{n-1}$ in \cref{e:thetan} can be
  rewritten as
  \begin{equation*}
    \tilde{s}_n=s_n+\frac{\theta_n}{1-\theta_n}(s_n-s_{n-1}).
  \end{equation*}
  By \cref{e:pa}, the function $x\mapsto x^2+\ln p(x)$ is convex on
  $\left[s_0,\infty\right[$; adding the affine function
  $x\mapsto-2s_{n+1}x+s_{n+1}^2$, we see that
  $x\mapsto(s_{n+1}-x)^2+\ln p(x)$ is convex as well. Since $\exp$ is
  convex and increasing, the function
  $x\mapsto e^{(s_{n+1}-x)^2}p(x)=\exp\big((s_{n+1}-x)^2+\ln p(x)\big)$
  is convex on $\left[s_0,\infty\right[$. Hence \cref{l:extrap}, applied
  with $\alpha:=\theta_n/(1-\theta_n)$, yields
  \begin{equation}
    \label{e:261118a}
    e^{(s_{n+1}-\tilde{s}_n)^2}p(\tilde{s}_n)
    \geq e^{(s_{n+1}-s_n)^2}p(s_n)
    +\frac{\theta_n}{1-\theta_n}\Big(e^{(s_{n+1}-s_n)^2}p(s_n)
    -e^{(s_{n+1}-s_{n-1})^2}p(s_{n-1})\Big).
  \end{equation}
  We multiply \cref{e:261118a} by
  $(1-\theta_n)(1+\beta_{n-1})\rho_ne^{-(s_{n+1}-s_n)^2}>0$ and treat the
  resulting terms separately. As for the left-hand side, \cref{e:pb},
  applied with $s:=\tilde{s}_n\geq s_0$ (recall that
  $S(\tilde{s}_n)=s_{n+1}$), gives
  \begin{equation*}
    e^{(s_{n+1}-\tilde{s}_n)^2}p(\tilde{s}_n)
    \leq\frac{p(s_{n+1})}{1+e^{-2f(s_{n+1})}},
  \end{equation*}
  and therefore, by \cref{e:srho},
  \begin{align*}
    (1-\theta_n)(1+\beta_{n-1})\rho_ne^{-(s_{n+1}-s_n)^2}
    e^{(s_{n+1}-\tilde{s}_n)^2}p(\tilde{s}_n)
     & \leq(1-\theta_n)(1+\beta_{n-1})\rho_n\,
    \frac{e^{-(s_{n+1}-s_n)^2}}{1+e^{-2f(s_{n+1})}}\,p(s_{n+1}) \\
     & =\rho_{n+1}p(s_{n+1}).
  \end{align*}
  On the right-hand side, the first term becomes
  $(1-\theta_n)(1+\beta_{n-1})\rho_np(s_n)$. By the definition of
  $\theta_n$ in \cref{e:thetan},
  \begin{equation*}
    \theta_n(1+\beta_{n-1})\rho_ne^{-(s_{n+1}-s_n)^2}
    e^{(s_{n+1}-s_{n-1})^2}=\beta_{n-1}\rho_{n-1},
  \end{equation*}
  so the second term becomes
  $\theta_n(1+\beta_{n-1})\rho_np(s_n)-\beta_{n-1}\rho_{n-1}p(s_{n-1})$.
  Altogether, we obtain
  \begin{align}
    \rho_{n+1}p(s_{n+1})
     & \geq(1+\beta_{n-1})\rho_np(s_n)-\beta_{n-1}\rho_{n-1}p(s_{n-1})
    \notag                                                             \\
     & =\rho_np(s_n)
    +\beta_{n-1}\big(\rho_np(s_n)-\rho_{n-1}p(s_{n-1})\big).
    \label{e:261118b}
  \end{align}
  We now prove by induction that $\rho_{n+1}p(s_{n+1})\geq\rho_np(s_n)$
  for every $n\geq0$. For $n=0$, this follows from \cref{e:261118b}
  because $\beta_{-1}=0$. If $\rho_np(s_n)\geq\rho_{n-1}p(s_{n-1})$ for
  some $n\geq1$, then \cref{e:261118b} and $\beta_{n-1}\geq0$ give
  $\rho_{n+1}p(s_{n+1})\geq\rho_np(s_n)$. Hence $(\rho_np(s_n))_{n\geq0}$
  is increasing, and in particular $\rho_np(s_n)\geq\rho_0p(s_0)$ for every
  $n\geq0$.
\end{proof}

\begin{corollary}[a uniform lower bound]
  \label{c:lower}
  Let $(\beta_n)_{n\geq0}$, $s_0$, $\rho_0$, $(\bx_n)_{n\geq0}$,
  $(s_n)_{n\geq0}$, and $(\rho_n)_{n\geq0}$ be as in \cref{p:orbit}, let
  $p\colon\left[s_0,\infty\right[\to\RPP$ be 
  as in \cref{e:p-univ}, and 
  let $p(\infty)$ be as in \cref{e:pinf}. Then
  \begin{equation}
    \label{e:lower}
    (\forall n\geq0)\quad
    \|\bx_n\|\geq\rho_n\geq\frac{\rho_0}{p(\infty)}>0.
  \end{equation}
\end{corollary}
\begin{proof}
  The first inequality holds because of \cref{p:orbit}\ref{p:orbit1} and
  $\|\bw(s_n)\|^2=1+e^{-2f(s_n)}\geq1$
  (recall \cref{e:bw} and \cref{e:Kurve}).
  The second one follows from
  \cref{p:mono,p:universal}, because $p(s_0)=1$ and $p\leq p(\infty)$.
\end{proof}

\begin{remark}
  \label{r:anymomentum}
  \cref{c:lower} holds for \emph{every} sequence of momentum coefficients in
  $\RP$. Hence \emph{no} choice of momentum coefficients
  makes the iterates converge strongly to $\bzero$, the unique minimizer
  of $F$.
\end{remark}

\section{Failure of strong convergence}
\label{s:main}

\begin{theorem}[FISTA may fail to converge strongly]
  \label{t:fista}
  Let $(\beta_n)_{n\geq 0}$ be in $\RP$,
  let $s_0\in\RP$ and $\rho_0\in\RPP$, and let $(\bx_n)_{n\geq0}$ and
  $(\by_n)_{n\geq0}$ be the sequences
  generated by \cref{e:inertial} with $\bx_0:=\rho_0\bw(s_0)$.
  Then the following hold:
  \begin{enumerate}[label=(\roman*), ref=(\roman*), font=\normalfont]
    \item \label{t:fista1}
          $\bx_n=\rho_n\bw(s_n)$ for every $n\geq0$, where
          $(s_n)_{n\geq0}$ and $(\rho_n)_{n\geq0}$ are generated by
          \cref{e:srho} and \cref{e:thetan}, and $(s_n)_{n\geq0}$ is strictly increasing with
          $s_n\to\infty$.
    \item \label{t:fista1.5}
          $(\bx_n)_\nnn$ is bounded
          $\Leftrightarrow$
          $(\rho_n)_\nnn$ is bounded
          $\Leftrightarrow$
          $\bx_n\weakly\bzero$.
          
    \item \label{t:fista3}
          If $(\bx_n)_{n\geq 0}$ is bounded,
          then $\rho_n\to\rho_\infty$, $\|\bx_n\|\to\rho_\infty$,
          
          where
          \begin{equation}
            \label{e:rhoinf}
            \rho_\infty\geq\rho_0\exp\bigg(-\frac12Q(s_0)-\frac{5}{4f'(s_0)}
            -\frac14\ln\big(1+e^{-2f(s_0)}\big)
            -\frac52\int_{s_0}^{\infty}\frac{d\tau}{f'(\tau)}\bigg)>0,
          \end{equation}
          and therefore $\bx_n\weakly \bzero$ but not strongly.
              
    \item \label{t:fista4}
          If $(\bx_n)_{n\geq 0}$ is bounded and $\bx_n-\by_n\to \bzero$,
          then $\by_n\weakly \bzero$ but not strongly.
  \end{enumerate}
{\color{black}
  In particular, neither $(\bx_n)_{n\geq0}$ nor 
 $(\by_n)_{n\geq 0}$ converges strongly.
  }
\end{theorem}
\begin{proof}
  \ref{t:fista1}: This is \cref{p:orbit}.

  \ref{t:fista1.5}: Because $s_n\to\infty$, we obtain
  $\bw(s_n)=(e^{-f(s_n)},u(s_n)) \weakly (0,0)$
  using \cite[Proposition~5.1]{BT26}.
  Because $\bx_n = \rho_n\bw(s_n)$ by \cref{t:fista1}, the equivalences follow.

  \ref{t:fista3}:
  By \cref{t:fista1.5}, $\bx_n\weakly \bzero$.
  By assumption, $M := \sup \{\|\bx_n\|\}_{n\geq 0}<\infty$.
  Let $p$ be as in
  \cref{p:universal}. By \cref{p:mono} and \cref{e:lower}, the sequence
  $(\rho_np(s_n))_{n\geq0}$ is increasing and bounded above by
  $Mp(\infty)$. This, combined with the facts that $p$ is increasing,
  $p(s_0)=1$, and $s_n\to\infty$, yields
  $\rho_n=\rho_np(s_n)/p(s_n)\to \rho_\infty$ for some
  $\rho_\infty\geq\rho_0p(s_0)/p(\infty)$. In view of \cref{e:pinf}, we
  have thus proved \cref{e:rhoinf}.
  Finally, by \ref{t:fista1} and \cref{f:f}\ref{f:f1}, we have
  $\|\bx_n\|=\rho_n\|\bw(s_n)\|=\rho_n\sqrt{1+e^{-2f(s_n)}}\to\rho_\infty$.

  \cref{t:fista4}: This follows from \cref{t:fista3}.
  
  {\color{black}
  ``In particular'' part: 
  If $(\bx_n)_{n\geq 0}$ is not bounded, then 
  it does not converge strongly. 
  If $(\bx_n)_{n\geq 0}$ is bounded, then 
  $\bx_n\weakly\bzero$ but not strongly by \ref{t:fista3}.
  In either case, $(\bx_n)_{n\geq 0}$ does not converge strongly. 
  If $(\by_n)_{n\geq 0}$ converged strongly, 
  say $\by_n\to \by$, then the continuity of $T$ would imply that $\bx_{n+1}=T\by_n\to T\by$, which is absurd.
  }
\end{proof}

\begin{corollary}[Beck--Teboulle's FISTA]\label{c:BT}
  Consider \cref{t:fista}, and assume additionally that $\beta_n = (t_n-1)/t_{n+1}$, where
  $t_0 = 1$ and $t_{n+1} = (1+\sqrt{1+4t_n^2})/2$ for $n\geq 0$.
  Then $\bx_n\weakly \bzero$ and $\by_n\weakly \bzero$, but
  neither convergence is strong.
\end{corollary}
\begin{proof}
  By \cite[Theorem~6.1]{BM26}, $\bx_n\weakly\bzero$
  and $\bx_n-\by_n\to\bzero$; consequently, 
  \cref{t:fista} is applicable.
\end{proof}

{\begin{corollary}[Chambolle--Dossal's FISTA]\label{c:CD}
    Consider \cref{t:fista}, and assume additionally that
    $\beta_n=(t_n-1)/t_{n+1}$, where $t_n=(n+a)/a$ for some $a\geq2$ and
    every $n\geq0$. Then $\bx_n\weakly\bzero$ and $\by_n\weakly\bzero$, but
    neither convergence is strong.
  \end{corollary}
  \begin{proof}
    If $a=2$, then 
    \cite[Theorem~6.1]{BM26} yields $\bx_n\weakly\bzero$ and
    $\bx_n-\by_n\to\bzero$. Now let $a>2$. Then \cite[Theorem~4.1]{CD15}
    yields $\bx_n\weakly\bzero$, and \cite[Corollary~3.2]{CD15} yields
    $\bx_n-\bx_{n-1}\to \bzero$; hence
    $\bx_n-\by_n=-\beta_{n-1}(\bx_n-\bx_{n-1})=-\frac{n-1}{n+a}(\bx_n-\bx_{n-1})\to\bzero$. In both cases, \cref{t:fista}
    is applicable.
  \end{proof}

  \begin{remark}[Nesterov's accelerated gradient]
    \label{r:nesterov}
    Our example also covers Nesterov's accelerated gradient method \cite{Nesterov} (i.e., without a proximal step). As in \cite[Remark~6.5]{BT26b}, set
    $\bK_1:=\bK$ and $\bK_2:=(2\Pj{\bH}-\bId)(\bK)$, the reflection of $\bK$
    across $\bH$, and consider the function
    \begin{equation*}
      G:=\tfrac14d_{\bK_1}^2+\tfrac14d_{\bK_2}^2\colon\bX\to\RR.
    \end{equation*}
    Then $G$ is convex and differentiable, with
    $\bId-\nabla G=\tfrac12\Pj{\bK_1}+\tfrac12\Pj{\bK_2}$ (see
    \cite[Corollary~12.31]{BC2017}).
    Moreover, $\argmin G=\bK_1\cap\bK_2=\{\bzero\}$, because
    $\bK_1\subseteq\RP\times X$ by \cref{e:bw} and \cref{e:bK},
    $\bK_2\subseteq\RM\times X$, and $\bH\cap\bK=\{\bzero\}$ by
    \cref{f:cone}\ref{f:cone2}. Since $(2\Pj{\bH}-\bId)(2\Pj{\bH}-\bId)=\bId$, \cite[Proposition~29.2(ii)]{BC2017} yields
    $\Pj{\bK_2}=(2\Pj{\bH}-\bId)\Pj{\bK}(2\Pj{\bH}-\bId)$. This implies
    \begin{equation*}
      (\forall\bz\in\bH)\quad
      (\bId-\nabla G)(\bz)
      =\tfrac12\Pj{\bK}\bz+\tfrac12(2\Pj{\bH}-\bId)\Pj{\bK}\bz
      =\Pj{\bH}\Pj{\bK}\bz.
    \end{equation*}
    Now let $(\bx_n)_{n\geq0}$ and $(\by_n)_{n\geq0}$ be as in
    \cref{t:fista}. Applying the linear operator $\Pj{\bH}$ to
    \cref{e:inertial} and using \cref{e:T}, we obtain
    $\Pj{\bH}\by_0=\Pj{\bH}\bx_0$ and, for every $n\geq0$,
    \begin{equation*}
      \Pj{\bH}\bx_{n+1}=\Pj{\bH}\Pj{\bK}\big(\Pj{\bH}\by_n\big)
      \quad\text{and}\quad
      \Pj{\bH}\by_{n+1}=\Pj{\bH}\bx_{n+1}
      +\beta_n\big(\Pj{\bH}\bx_{n+1}-\Pj{\bH}\bx_n\big).
    \end{equation*}
    Thus $(\Pj{\bH}\bx_n)_{n\geq0}$ and $(\Pj{\bH}\by_n)_{n\geq0}$ are the
    sequences generated by Nesterov's method for $G$ with step size $1$ and
    momentum coefficients $(\beta_n)_{n\geq0}$, started at
    $\Pj{\bH}\bx_0=(0,\rho_0u(s_0))$. By \cref{t:fista}\ref{t:fista1},
    $\Pj{\bH}\bx_n=(0,\rho_nu(s_n))$, so if $(\bx_n)_{n\geq0}$ is bounded and $\bx_n-\by_n\to\bzero$ (for instance, under the
    assumptions of \cref{c:BT} or \cref{c:CD}), then
    \cref{t:fista}\ref{t:fista1.5} and \ref{t:fista3} yield
    $\Pj{\bH}\bx_n\weakly\bzero$, $\Pj{\bH}\by_n\weakly\bzero$,
    $\|\Pj{\bH}\bx_n\|=\rho_n\to\rho_\infty>0$, and $\|\Pj{\bH}\by_n\|\to\rho_\infty>0$.
  \end{remark}}

\section*{Acknowledgments}
\small
The research of HHB was partially supported by a Discovery Grant
of the Natural Sciences and Engineering Research Council of
Canada.

\section*{AI statement}
\small
The authors used ChatGPT 6.2 Astra and {Claude Opus 5.5} for verification
and simplification of some of the arguments.

\end{document}